\documentclass[11pt]{article}
\usepackage{amsmath,amssymb,amsthm}
\usepackage[letterpaper,margin=1in,headheight=15pt,headsep=14pt,footskip=27pt]{geometry}
\usepackage{xcolor}
\definecolor{ink}{HTML}{173F58}
\usepackage[colorlinks=true,urlcolor=ink,linkcolor=ink,citecolor=ink,
pdfauthor={Zhang Zhihao and Du Xiaoxiao},
pdftitle={Isolating a prescribed pair of prime determinants in a positive matrix sum}]{hyperref}
\newtheorem{thm}{Theorem}
\newtheorem{lem}[thm]{Lemma}

\newcommand{\ZZ}{\mathbb Z}
\newcommand{\FF}{\mathbb F}
\newcommand{\mat}[4]{\begin{pmatrix}#1&#2\\#3&#4\end{pmatrix}}
\newcommand{\sm}[4]{\left(\begin{smallmatrix}#1&#2\\#3&#4\end{smallmatrix}\right)}
\newcommand{\DD}{\Delta}
\newcommand{\cont}{\operatorname{cont}}
\newcommand{\authorline}{Zhang Zhihao and Du Xiaoxiao}
\title{Isolating a prescribed pair of prime determinants in a positive matrix sum}
\author{\authorline}
\date{}
\begin{document}
\setlength{\abovedisplayskip}{8pt plus 2pt minus 3pt}
\setlength{\belowdisplayskip}{8pt plus 2pt minus 3pt}
\thispagestyle{plain}
\begin{center}
{\LARGE\bfseries Isolating a prescribed pair of prime determinants\\[4pt] in a positive matrix sum\par}
\vspace{9pt}
{\large\authorline\par}
\end{center}
\begin{abstract}
Fix two primes $P,Q$, possibly equal, and an integer $K\ge\max(P,Q)$.
We construct positive integral $2\times2$ matrices $A$ with arbitrarily large minimum entry and determinant such that, up to exchange, exactly one decomposition $A=X+Y$ into positive integral matrices has both determinants in $[2,K]$. The summands have determinants $P,Q$, and uniqueness holds even against competitors with composite determinants. The content of $A$ is $1$ for distinct primes and $2$ for equal primes. For each competing ordered pair with the same nonzero difference as $P,Q$, two reflections yield a residue modulo a suitable prime at which the prescribed discriminant is a square and the competing discriminant is a nonsquare. A separate construction treats equal primes.
\end{abstract}

\section{The isolation problem}
A positive matrix has strictly positive entries. All matrices below are $2\times 2$ integer matrices. The content $\cont(A)$ is the positive gcd of the entries of a nonzero matrix $A$. For an integer $K\ge2$, put
\[
 \mathcal S_K(A)=\{(U,V): U,V>0,\ U+V=A,\ 2\le\det U,\det V\le K\}.
\]
In particular, no primality test occurs in this definition.

\begin{thm}\label{main}
Let $P,Q$ be primes. For any integers $K\ge\max(P,Q)$ and $L$, there exist positive matrices $A,X,Y$ with every entry of $A$ and $\det A$ greater than $L$, such that
\[
 \det X=P,\qquad \det Y=Q,\qquad X\ne Y,\qquad
 \mathcal S_K(A)=\{(X,Y),(Y,X)\}.
\]
One may take $A$ with equal first-column entries and with $\cont(A)=1$ if $P\ne Q$, or $\cont(A)=2$ if $P=Q$.
\end{thm}

The target $A$ depends on $K$. Enlarging the interval for a fixed $A$ can destroy uniqueness. For example,
\[
 \mat565{26}=\mat154{25}+\mat4111=\mat154{24}+\mat4112 .
\]
The determinant pairs are $(5,3)$ and $(4,7)$. Only the first decomposition, up to exchange, occurs for $K=6$. The second enters at $K=7$. For a repeated prime, $\sm8{30}8{126}=\sm1{24}5{123}+\sm7633$ has content $2$ on the left and determinants $3,3$ on the right. This split is unique up to exchange at $K=6$. Both claims follow by enumerating the strictly interior choices of the first summand.

\section{Relation to earlier results}
Over $\ZZ$ without sign restrictions, Vaserstein proved existence for any common determinant in dimension two \cite[Theorem 5.15]{Li}. For a nonzero target and prescribed determinants $p,q$, Bloy's criterion is $\cont(A)\mid p-q$ \cite{Bloy,Hu,Li}. Thus our targets of content $1$ admit every integral determinant pair over $\ZZ$. A change of basis need not preserve $0<U<A$.

For positive matrices $A=\sm abcd$, YueNing0327 \cite{Yue} fixes $a,b,c\ge2$ and finds arbitrarily large $d$ admitting a decomposition into positive matrices of prime determinant, with both primes above a prescribed bound in every such decomposition. A further construction allows a prescribed progression for $d$ in the range $a\ge5$, $b,c\ge3$.

For fixed $K$, retaining a bounded pair as $d$ grows forces $(b-1)(c-1)$ to grow. Indeed, if $U=\sm xyzw$ and $(U,A-U)\in\mathcal S_K(A)$, then $w\le xw=\det U+yz\le K+(b-1)(c-1)$. Applying the same bound to $d-w$ gives
\[
 d\le 2\bigl(K+(b-1)(c-1)\bigr).
\]
YueNing0327 also considers families in which all four entries grow \cite{YueRays}. For a fixed positive $M$ with $\det M>0$ and any lower bound, all sufficiently large multiples $nM$ admit a split with equal prime determinants above that bound. Along $A+tB$ with $B$ positive of rank one and $\det(A+tB)$ eventually at least $8$, one can obtain distinct primes in a fixed bounded interval for every sufficiently large integer $t$. The interval may depend on the ray and the chosen lower bound.

One example in \cite{YueRays} even keeps the pair $(5,3)$ fixed. For $n\ge6$,
\[
 \mat nnn{n+1}=\mat2155+\mat{n-2}{n-1}{n-5}{n-4}.
\]
Transposing both summands gives a second decomposition of the same target. The summand of determinant $5$ changes, so the two decompositions differ even up to exchange. Theorem~\ref{main} prescribes $P,Q,K$ before choosing the target and excludes all other summands within the interval, including those realizing the same pair.

\section{A necessary square and a local separation lemma}
Write
\begin{equation}\label{coords}
 A=\mat gB g{B+h},\qquad h=gH,\qquad
 U=\mat zy{z+r}{y+W},\qquad V=A-U,
\end{equation}
where $g,B,H$ are positive integers. Put $m=gh$, $p=\det U$ and $q=\det V$. Expansion gives
\begin{align}
 p&=zW-ry, & p-q&=gW-gh+zh-rB, \label{line}\\
 (m+p-q-2zh)^2-\DD_{p,q}(m)&=4rh(Bz-gy),&
 \DD_{p,q}(m)&=(m-p-q)^2-4pq. \label{square}
\end{align}
Consequently $\DD_{p,q}(m)$ is a square modulo every prime dividing $r$. Throughout the paper zero counts as a square.

Assume $h>2K$. Exchanging summands changes $r$ to $-r$, and $r=0$ is impossible for a pair in $\mathcal S_K(A)$. Indeed, in this case $p=zW$ and $q=(g-z)(h-W)$ imply $0<W\le K$ and $0<h-W\le K$. Thus each unordered decomposition represented in $\mathcal S_K(A)$ has a unique orientation with
\begin{equation}\label{orient}
 0<r<g,\qquad 0<z<g-r,\qquad rB\equiv q-p\pmod g .
\end{equation}

Conversely, retain $h>2K$. Suppose $0<r<g$, $0<z<g-r$, $2\le p,q\le K$ and the second equation in \eqref{line} gives an integer $W>h$. If $r\mid zW-p$, put $y=(zW-p)/r$. Then $zW>p$, so $y>0$. Moreover,
\[
 r(B+h-y-W)=q+(g-z-r)(W-h)>0 .
\]
Thus $B-y>W-h>0$, and $U,V$ are positive with determinants $p,q$.

\begin{lem}\label{separation}
For positive integers $p,q$ and any odd prime $\ell\nmid pq$, some $m\in\FF_\ell$ has $\DD_{p,q}(m)$ nonsquare. If $P-Q=p-q\ne0$ and $(P,Q)\ne(p,q)$ with all four entries positive, there are arbitrarily large primes $\ell$ for which one can also require $\DD_{P,Q}(m)$ to be a square.
\end{lem}
\begin{proof}
For $a\ne0$ write
\[
 T(S,a)=\{m\in\FF_\ell:\exists w\in\FF_\ell,\ (m-S)^2-a=w^2\}.
\]
The factorization $(m-S-w)(m-S+w)=a$ gives exactly $\ell-1$ pairs $(m,w)$, one for each nonzero first factor. Thus $T(S,a)$ is nonempty and proper. Taking $S=p+q$ and $a=4pq$ proves the first assertion.

For the second assertion the equal differences and distinct ordered pairs imply $P+Q\ne p+q$. Take $\ell$ large enough that the centers remain distinct and the four entries remain nonzero. We may require $PQpq$ to be a square modulo $\ell$. Indeed, for arbitrarily large $N$ any prime divisor of $PQpq(N!)^2-1$ exceeds $N$ and has this property. Scaling the displacement from the first center by a square root of $pq/(PQ)$ and recentering at the second gives a bijection from $T(P+Q,4PQ)$ to $T(p+q,4pq)$.

Each set is invariant under reflection about its center. If the two sets coincided, their common value would be invariant under the composition of these reflections, a nonzero translation. This translation generates the additive group of $\FF_\ell$, contradicting properness and nonemptiness. Take $m$ in the first set outside the second.
\end{proof}

\section{Distinct prescribed primes}\label{unequal}
Exchange the names if needed so that $P>Q$, and put $D=P-Q$. We choose $B$ invertible modulo $g$ to fix the offset $r$ for each ordered pair. For the prescribed pair we place $r$ close to $g$. Then $0<z<g-r$ confines $z$ to a short interval on which we can turn a congruence into an equality. For integer parameters $x,s,c,k$ set
\begin{equation}\label{params}
\begin{aligned}
 F(z)&=sz(Ds-z), & E(z)&=Ps-z, & C&=x(Ds-x)c,\\
 t&=1+F(x)c=1+Cs, & g&=t+Ds, & H&=kt-E(x)c,\\
 h&=gH, & B&=h+g-C-D, & m&=g^2H .
\end{aligned}
\end{equation}
The target is \eqref{coords}. Eventually the parameters will be positive and will satisfy
\begin{equation}\label{room}
 s>\max\{L,10,Qx^2+x\},\qquad
 t>\max\{Ks,2s(Ps)^3\},\qquad H>2K.
\end{equation}
In particular $B\ge h$, $g>L$ and $h>2K$. The identities
\[
 g=1+(C+D)s,\qquad Bs\equiv1\pmod g,\qquad
 F(x)H\equiv E(x)\pmod t
\]
follow immediately, the last from $F(x)c=t-1$. The middle identity gives $\cont(A)=1$.

For any candidate with $(p,q)=(P,Q)$, equations \eqref{orient} force $r=t$. Indeed $0<t=g-Ds<g$. More generally, $Ks<g$ gives
\begin{equation}\label{offset}
 r=\begin{cases}
 (q-p)s & (p<q),\\
 g-(p-q)s & (p>q).
 \end{cases}
\end{equation}
No equal pair occurs in this orientation. At $r=t$ with $(p,q)=(P,Q)$, the second equation of \eqref{line} becomes
\begin{equation}\label{W}
 W=(g+t-z)H+t-C.
\end{equation}
Multiplying $zW-P$ by $s$ and using $Cs=t-1$ and $g\equiv Ds\bmod t$ shows
\begin{equation}\label{linecong}
 t\mid zW-P \quad\Longleftrightarrow\quad F(z)H\equiv E(z)\pmod t ,
\end{equation}
since $\gcd(s,t)=1$. In particular $z=x$ works. We have $0<x<Ds$, and $x<t$ and $t>C$ give $W>h$. The positivity check following \eqref{orient} produces the required split.

\subsection{Eliminating the other determinant pairs}
For each ordered $(p,q)\ne(P,Q)$ in $[2,K]^2$ with $p\ne q$, we choose a separate prime $\ell>4K$ and residues of $x,s,c,k$ so that the corresponding expression for $r$ in \eqref{offset} vanishes modulo $\ell$ and $\DD_{p,q}(m)$ is a nonsquare there. All computations in the next three paragraphs are in $\FF_\ell$.

\paragraph{If $p<q$.}
Take $s=0$. Then $g=t=1$ and $r=0$ in the field. With $x=c=0$ the parameter $k$ gives any $m$ we want. Use the first part of Lemma~\ref{separation}.

\paragraph{If $p>q$ and $p-q\ne D$.}
Set $s=1$ and $x=-1$. Since $F(x)=-(D+1)$, we can choose $c$ with $t=p-q-D$. Now $g=p-q$ and $r=0$ in the field. Both $g$ and $t$ are nonzero, so varying $k$ again gives all $m$.

\paragraph{If $p-q=D$.}
Here $r=t$, so forcing $r=0$ removes our freedom to vary $H$ through $k$. Choose $\ell,m$ by the second part of Lemma~\ref{separation}. We have $m\ne0$ since $\DD_{p,q}(0)=(p-q)^2$. The equation
\[
 m u(1-u)=P-Du
\]
has discriminant $(m+D)^2-4mP=\DD_{P,Q}(m)$ and hence has a root $u$. Neither $0$ nor $1$ is a root. Take $s=1$, $x=Du$, $c=-1/F(x)$ and $k=0$. Then $t=0$, $g=D$ and
\[
 g^2H=D^2\frac{P-Du}{D^2u(1-u)}=m.
\]

Combine these finitely many choices by the Chinese remainder theorem in each parameter. In the resulting residue classes take first $x>0$, then $s$, then $c>0$, then $k>0$ large enough for \eqref{room}. This is possible since $F(x)>0$ after $s$ is chosen, and $t>0$ after $c$ is chosen. With no competitors there are no congruence restrictions. For every unwanted pair its assigned prime now divides the actual positive $r$ that \eqref{offset} would require. This contradicts \eqref{square}.

\subsection{Eliminating a second split with the same pair}
For a surviving split, $0<z<Ds$ and \eqref{linecong} give
\[
 t\mid F(z)E(x)-F(x)E(z).
\]
For $u=x,z$, we have $0<F(u)<s(Ps)^2$ and $0<E(u)<Ps$. By \eqref{room} the difference has absolute value less than $t$, so it vanishes. Factoring and cancelling $-s$ gives
\[
 (z-x)\big((Ps-x)z-Ps(Ds-x)\big)=0.
\]
If the second factor were zero, reducing modulo $Ps-x$ would give $Ps-x\mid Qsx$, since $Ps\equiv x$ and $Ds-x\equiv-Qs$. Multiplying by $P$ gives $Ps-x\mid Qx^2$, whereas $Ps-x>Qx^2>0$. Thus $z=x$. Equations \eqref{W} and \eqref{line} determine $W$ and $y$ uniquely.

\section{Equal prescribed primes}\label{equal}
Suppose now $Q=P$. For equal determinants, \eqref{orient} requires $g\mid rB$. The inverse of $B$ used in Section~\ref{unequal} would exclude the desired pair. Instead we arrange $\gcd(g,B)=2$, so that the only possible positive offset for equal determinants is $g/2$. We first select a modulus to separate the diagonal pairs.

\begin{lem}\label{diagonal}
There is a squarefree integer $M>4P$ coprime to $4P$ such that for each $2\le p\le K$ with $p\ne P$ some prime $\ell\mid M$ makes $P(P-p)$ a nonsquare modulo $\ell$.
\end{lem}
\begin{proof}
For $p>P$ choose a large prime $\ell\equiv-1\bmod 4P(p-P)$. Then $-1$ is a nonsquare and $P(p-P)$ is a square modulo $\ell$. Indeed each odd prime divisor $u$ of the product has $(u/\ell)=1$ by quadratic reciprocity, since $\ell\equiv-1\bmod u$ and $\ell\equiv3\bmod4$. If the product is even then $\ell\equiv-1\bmod8$, so $(2/\ell)=1$ as well. Here $(\cdot/\ell)$ denotes the Legendre symbol.

For $p<P$ the prime $P$ is odd. Choose $\ell\equiv1\bmod 4(P-p)$ in a nonzero nonsquare class modulo $P$. The moduli are coprime. Quadratic reciprocity and its supplement at $2$ give $((P-p)/\ell)=1$ and $(P/\ell)=(\ell/P)=-1$. In both cases Dirichlet's theorem on primes in arithmetic progressions allows us to use distinct primes exceeding $4K$. Take their product, including one extra prime above $4K$ if necessary.
\end{proof}

\subsection{The construction and the diagonal pairs}
We use two coprime moduli. Modulo $M$ the desired quadratic congruence will have a double root, while modulo $n$ it will become linear. Choose $M$ by Lemma~\ref{diagonal} and fix a positive integer $J$ with $4PJ\equiv1\bmod M$. For positive integers $a,v,w$ put
\begin{equation}\label{equalparams}
\begin{aligned}
 s&=1+Ma,& n&=1+sMv,& t&=Mn,& H&=n(J+Mw),\\
 g&=2t,& h&=gH,& b&=1+M^2av+t(h+1),& B&=2b .
\end{aligned}
\end{equation}
Use the matrix $A$ in \eqref{coords}. We shall take $a>\max\{10,L\}$, $v>K$, $w>2K$. Then $n>s$, $t>Ks$, $b>h>2K$, and the size requirements on $A$ hold. The identity
\[
 bs-1=t\big(a+s(h+1)\big)
\]
gives $\gcd(b,t)=1$, hence $\cont(A)=2$. For every oriented candidate, \eqref{orient} now yields
\begin{equation}\label{index}
 2r=2it+(q-p)s,\qquad i\in\{0,1,2\},
\end{equation}
because $0<r<2t$ and $|q-p|s<t$.

For $p=q$ we have $r=t$. Equation~\eqref{line} gives
\begin{equation}\label{equalW}
 W=h+b-zH,\qquad z(b-zH)\equiv p\pmod t,\qquad 0<z<t .
\end{equation}
Reduction modulo $M$ uses $b\equiv1$ and $4PH\equiv1$, and gives
\begin{equation}\label{reduced}
 (z-2P)^2\equiv4P(P-p)\pmod M .
\end{equation}
Lemma~\ref{diagonal} forces $p=P$. As $M$ is squarefree, $z\equiv2P\bmod M$. Reduction modulo $n$ instead gives $z\equiv Ps\bmod n$, since $n\mid H$ and $bs\equiv1\bmod n$. These two conditions determine $z$ modulo $t$, as $\gcd(M,n)=1$.

In fact $x=P(s+n)$ satisfies both conditions, because $s\equiv n\equiv1\bmod M$ and $x\equiv Ps\bmod n$. They imply the congruence in \eqref{equalW} since modulo $M$ the completion of the square in \eqref{reduced} is reversible, and modulo $n$ we have $xb\equiv P$. Also $0<x<2Pn<t$. Thus $z=x$ is the unique possibility. For this choice $W>h$ because $xH<tH=h/2<b$. The construction after \eqref{orient} yields the unique oriented solution with equal determinants.

\subsection{Removing unequal pairs}
It remains to choose $a,v,w$ to exclude unequal pairs. For each ordered pair $2\le p,q\le K$ with $p\ne q$ and each $i=0,1,2$, assign a different prime $\ell>4K$ not dividing $M$. We choose residues in $\FF_\ell$ to make the right side of \eqref{index} zero.
\begin{itemize}
\item For $i=0$, choose $a$ so $s=0$, hence $n=1$.
\item For $i=1,2$, choose $a=0$, hence $s=1$, and choose $v$ so that $n=(p-q)/(2iM)$.
\end{itemize}
In both cases $n\ne0$. Consequently
\[
 m=g^2H=4M^2 n^3(J+Mw)
\]
ranges over the entire field as $w$ varies. Choose $w$ by Lemma~\ref{separation} so that $\DD_{p,q}(m)$ is a nonsquare. After combining the residue conditions by the Chinese remainder theorem, lift each parameter above its required lower bound. Any solution for an unequal pair would have one of the three indices in \eqref{index}. Its assigned odd prime would divide $r$, contradicting \eqref{square}.

In both constructions $r>0$, so the summands are distinct. Reversing them gives the only other ordering, proving Theorem~\ref{main}.\hfill\qedsymbol

\section*{Methodology}
\begingroup\small
\subsection*{Formal verification and finite checks}
The accompanying Lean 4 file \texttt{Isolation.lean} proves Theorem~\ref{main} as \texttt{Isolation.prescribed}. The formal theorem states an equivalence for all ordered pairs of integer matrices. Taking the prescribed pair in this equivalence gives existence. Its predicate \texttt{columnContent} includes divisibility of every entry and a B\'ezout identity on the top row. The proof imports Mathlib and has no additional analytic hypothesis.

The auxiliary scripts compare exhaustive enumeration with linear elimination on small matrices. They also check local obstructions and enumerate all admissible offsets and positions in two constructed examples. The proof uses no search output. The guide lists commands for compilation, an axiom audit and kernel replay.

\subsection*{AI use}
Both authors used OpenAI Codex (including GPT-6) extensively to formulate the isolation question, develop the local obstructions and the two constructions, search for related work, and draft, review and revise the proofs and all sections of this manuscript. Codex also produced the Lean formalization, verification scripts and finite checks. The authors take responsibility for the results, references and presentation.
\endgroup


\begin{thebibliography}{9}\small
\bibitem{Bloy} G. Bloy, \href{https://www.jstor.org/stable/2690674}{Goldbach's problem in matrix rings}, \emph{Math. Mag.} \textbf{69} (1996), 136--137.
\bibitem{Hu} W. Hu, \href{https://www.wemath.cn/huwei/paper/Hu-0511.pdf}{Goldbach's problem in the matrix ring over a principal ideal domain}, \emph{Northeast. Math. J.} \textbf{21} (2005), 355--364, Theorem 3.1.
\bibitem{Li} H. Li, \href{https://arxiv.org/abs/2306.17769v2}{Some discussions on the Goldbach conjecture}, arXiv:2306.17769v2 (2023), Theorems 5.15 and 5.19.
\bibitem{Yue} YueNing0327, \href{https://github.com/CGandGameEngineLearner/goldbach-proofs/discussions/11237\#discussioncomment-20412694}{Exclusion of small determinant primes} and \href{https://github.com/CGandGameEngineLearner/goldbach-proofs/discussions/11237\#discussioncomment-20414253}{the extension to prescribed progressions}, public research notes in Chinese, Goldbach proof project, GitHub discussion 11237 (2026).
\bibitem{YueRays} YueNing0327, \href{https://github.com/CGandGameEngineLearner/goldbach-proofs/discussions/11237\#discussioncomment-20413022}{Equal prime determinants for multiples of a fixed matrix} and \href{https://github.com/CGandGameEngineLearner/goldbach-proofs/discussions/11237\#discussioncomment-20414969}{bounded distinct primes along positive rank-one directions}, public research notes in Chinese, Goldbach proof project, GitHub discussion 11237 (2026).
\end{thebibliography}
\end{document}